\documentclass[11pt,a4paper]{article}
\usepackage[T1]{fontenc}
\usepackage{lmodern}
\usepackage[a4paper,margin=1in]{geometry}
\usepackage{microtype}
\usepackage{amsmath,amssymb,amsthm}
\usepackage{enumitem,needspace,booktabs}
\usepackage{tikz}
\usepackage[font=small,labelfont=bf,labelsep=period]{caption}
\usepackage[hidelinks]{hyperref}
\hypersetup{pdftitle={B-colorings of planar graphs with 2Delta+4 colors},
 pdfsubject={Rainbow four-cycles in planar edge-colorings},
 pdfkeywords={planar graph, B-coloring, rainbow cycle, edge-coloring}}
\usepackage[sort&compress,nameinlink,noabbrev,capitalise]{cleveref}

\newtheorem{theorem}{Theorem}
\newtheorem{lemma}{Lemma}
\numberwithin{equation}{section}
\newtheorem{conjecture}{Conjecture}
\setlist{topsep=4pt,itemsep=2pt,parsep=0pt}
\makeatletter
\renewcommand{\maketitle}{%
  \thispagestyle{plain}%
  \begin{center}
    {\LARGE\bfseries\@title\par}
    \ifx\@author\@empty\else
      \vspace{.8em}
      {\large\begin{tabular}[t]{c}\@author\end{tabular}\par}
    \fi
    \ifx\@date\@empty\else
      \vspace{.6em}{\normalsize\@date\par}
    \fi
  \end{center}
  \@thanks
  \vspace{.6em}}
\makeatother

\title{$B$-colorings of planar graphs with $2\Delta+4$ colors}

\author{%
  \parbox{\dimexpr\textwidth-2\tabcolsep\relax}{%
    \centering
    Xiaoxue Hu\textsuperscript{1},
    Jiangxu Kong\textsuperscript{2,}\thanks{%
      Corresponding author.
      E-mail: kjx@hznu.edu.cn.%
    }
    and Yu Xue\textsuperscript{1}\\[6pt]
    \small
    \textsuperscript{1}School of Science,
    Zhejiang University of Science and Technology,
    Hangzhou 310023, China\\[2pt]
    \textsuperscript{2}School of Mathematics,
    Hangzhou Normal University,
    Hangzhou 311121, China
  }%
}

\date{}

\begin{document}
\begingroup
  \renewcommand{\thefootnote}{\fnsymbol{footnote}}
  \maketitle
\endgroup
\begin{abstract}
A $B$-coloring of a graph is a proper edge-coloring in which every $4$-cycle receives four distinct colors. We prove that every planar graph of maximum degree $\Delta$ admits a $B$-coloring with at most $2\Delta+4$ colors. This confirms a conjecture of Kong, Wang, and Zheng by settling the remaining cases $5\le\Delta\le8$, and improves the recent bound $\max\{2\Delta+4,22\}$ of Martin, Ruszink\'o, and S\'ark\"ozy in this range. The additive constant $4$ is best possible, since the octahedron has maximum degree $4$ and requires $12$ colors.
\end{abstract}
\medskip

\section{Introduction}

All graphs in this paper are finite and simple. For a graph $G$, let $V(G)$ and $E(G)$ denote its vertex set and edge set, respectively. Write $\delta(G)$ for its minimum degree and $\Delta=\Delta(G)$ for its maximum degree. For $v\in V(G)$, let $d_G(v)$ denote its degree, $N_G(v)$ its neighborhood, and $N_G[v]=N_G(v)\cup\{v\}$ its closed neighborhood. A \emph{$k$-vertex} is a vertex of degree $k$. For disjoint sets $X,Y\subseteq V(G)$, let $E_G(X,Y)$ be the set of edges with one endpoint in $X$ and the other in $Y$. For a positive integer $k$, write $[k]=\{1,\ldots,k\}$. A graph is \emph{planar} if it can be drawn in the plane so that distinct edges meet only at common endpoints. A \emph{plane graph} is a planar graph together with a fixed embedding in the plane. 

An edge-coloring of a graph $G$ is \emph{proper} if adjacent edges receive distinct colors. A \emph{$B$-coloring} of $G$ is a proper edge-coloring in which every $4$-cycle is \emph{rainbow}, that is, its four edges receive distinct colors. The \emph{$B$-chromatic index} of $G$, denoted by $q_B(G)$, is the minimum number of colors in a $B$-coloring of $G$. Gy\'arf\'as and S\'ark\"ozy~\cite{GS2023} introduced this parameter in their study of variants of strong edge-coloring and the $(7,4)$-conjecture.

Gy\'arf\'as, Martin, Ruszink\'o, and S\'ark\"ozy~\cite{GMRS2024} proved that $q_B(G)\le 2\Delta+8$ for every planar graph $G$; a corrected proof appears in~\cite{GMRSerratum}. They also established the sharp bound $q_B(G)\le 2\Delta$ for bipartite planar graphs. For $\Delta\ge2$, equality holds for $K_{2,\Delta}$, since any two of its edges are adjacent or opposite on a $4$-cycle. They further conjectured that $q_B(G)\le 2\Delta$ for every planar graph of sufficiently large maximum degree.

Kong, Wang, and Zheng~\cite{KWZ2026} proved that every planar graph $G$ satisfies $q_B(G)\le 2\Delta+6$. They improved this bound to $2\Delta+4$ when $\Delta\ge12$ and to $2\Delta$ when $\Delta\ge38$, thereby confirming the conjecture of Gy\'arf\'as et al.\ for planar graphs of sufficiently large maximum degree. They also proved that $q_B(G)\le12$ when $\Delta=4$. For connected planar graphs with $\Delta\le4$, Zhang and Wang~\cite{ZW2026} proved that $q_B(G)\le 2\Delta+2$ unless $G$ is the octahedron, for which $q_B(G)=12$. For the intermediate degrees, Kong, Wang, and Zheng proposed the following conjecture~\cite{KWZ2026}.

\begin{conjecture}\label{conj:KWZ}
Every planar graph $G$ with $5\le\Delta(G)\le11$ satisfies
\(
q_B(G)\le 2\Delta(G)+4.
\)
\end{conjecture}

Martin, Ruszink\'o, and S\'ark\"ozy~\cite{MRS2027} proved that $q_B(G)\le\max\{2\Delta+4,22\}$ for every planar graph $G$. Their bound establishes \cref{conj:KWZ} for $9\le\Delta\le11$. In this paper, we settle the remaining cases $5\le\Delta\le8$.

Together with the previously known cases, our result gives a sharp bound for planar graphs of arbitrary maximum degree.

\begin{theorem}\label{thm:all-planar}
Every planar graph $G$ satisfies
\(
q_B(G)\le 2\Delta(G)+4.
\)
\end{theorem}

For the inductive proof, we fix an upper bound $D$ on the maximum degree. This allows us to use the same set of $2D+4$ colors throughout the induction, even when deleting a vertex lowers the maximum degree.

\begin{theorem}\label{thm:planar-bound}
Let $D\ge5$ be an integer. Every planar graph $G$ with $\Delta(G)\le D$ admits a $B$-coloring with at most $2D+4$ colors.
\end{theorem}

For $\Delta(G)\ge5$, the upper bound in \cref{thm:all-planar} follows from \cref{thm:planar-bound} by taking $D=\Delta(G)$. If $\Delta(G)\le2$, then each component of $G$ is a path, a cycle, or an isolated vertex, so four colors suffice. For $\Delta(G)=3$, Gy\'arf\'as et al.~\cite{GMRS2024} proved that $q_B(G)\le6$, and for $\Delta(G)=4$, Kong, Wang, and Zheng~\cite{KWZ2026} proved that $q_B(G)\le12$. This covers all maximum degrees.


\section{Local extension bounds}\label{sec:extension}

Two edges of a $4$-cycle are \emph{opposite} if they have no common endpoint. Two distinct edges of $G$ are \emph{$B$-conflicting} if they are adjacent or are opposite on a $4$-cycle of $G$. Thus an edge-coloring of $G$ is a $B$-coloring if and only if it assigns distinct colors to every pair of $B$-conflicting edges. Let $\mathcal{C}$ be a finite set of colors, and let $\varphi$ be a $B$-coloring of a subgraph $H$ of $G$ using colors from $\mathcal{C}$. For each uncolored edge $e\in E(G)\setminus E(H)$, let $F_\varphi(e)$ be the set of colors on edges of $H$ that are $B$-conflicting with $e$ in $G$. The set of colors available for $e$ is $A_\varphi(e)=\mathcal{C}\setminus F_\varphi(e)$.

For $v\in V(G)$, let $E_G(v)$ denote the set of edges incident with $v$. To extend a $B$-coloring $\varphi$ of $G-v$ to $G$, we seek pairwise distinct colors $c_e\in A_\varphi(e)$ for all $e\in E_G(v)$. Such a choice is a \emph{system of distinct representatives} (SDR)
for the family $(A_\varphi(e))_{e\in E_G(v)}$. More generally, let
$I$ be a finite index set and let $(A_i)_{i\in I}$ be a family of
sets indexed by $I$. By Hall's theorem~\cite{Hall1935}, this family
has an SDR if and only if
\[
  \left|\bigcup_{i\in J} A_i\right|\ge |J|
  \qquad\text{for every } J\subseteq I.
\]
In our application, $I=E_G(v)$.

\begin{lemma}\label{lem1}
Let $v\in V(G)$, and let $\varphi$ be a $B$-coloring of $G-v$ using colors from $\mathcal{C}$. If the family $(A_\varphi(e))_{e\in E_G(v)}$ has an SDR, then $\varphi$ extends to a $B$-coloring of $G$ using colors from $\mathcal{C}$.
\end{lemma}

\begin{proof}
Assign to each edge $e\in E_G(v)$ its representative in $A_\varphi(e)$. These colors are pairwise distinct and avoid all conflicts with edges of $G-v$. On every $4$-cycle through $v$, the two edges in $G-v$ are adjacent and hence have distinct colors. Thus the resulting coloring is a $B$-coloring of $G$.
\end{proof}

Fix an integer $D\ge5$, and let $\mathcal{C}=[2D+4]$. Let $G$ be
a plane graph with $\Delta(G)\le D$, and fix $v\in V(G)$. Put
$H=G-v$, and let $\varphi$ be a $B$-coloring of $H$ using colors
from $\mathcal{C}$. For each $x\in N_G(v)$, write
\[
  F_x=F_\varphi(vx)
  \qquad\text{and}\qquad
  A_x=\mathcal{C}\setminus F_x.
\]

Suppose that the neighbors of $v$ can be ordered as
$x_1,\ldots,x_k$ so that $|A_{x_i}|\ge i$ for every $i\in[k]$.
We can then choose an SDR greedily in this order, since at step
$i$ at most $i-1$ colors have already been chosen.
By \cref{lem1}, $\varphi$ extends to a $B$-coloring of $G$.

To extend $\varphi$ to $G$, it suffices to choose a distinct color
from each of these sets. This can be done greedily if the neighbors
of $v$ can be ordered as $x_1,\ldots,x_k$ so that $|A_{x_i}|\ge i$
for every $i\in[k]$. At step $i$, at most $i-1$ colors have already
been chosen, so $A_{x_i}$ contains an unused color.

We omit the subscript $G$ when writing neighborhoods in $G$.
Let $Q=G[N(v)]$, and fix $x\in N(v)$. Each color in $F_x$ appears
on an edge of $H$ that is either incident with $x$ or opposite to
$vx$ on a $4$-cycle of $G$. To count the opposite edges, we first
consider those with an endpoint outside $N(v)$ and then those in $Q$.

For each $z\in V(G)\setminus N[v]$, let $T(z)=N(z)\cap N(v)$.
Fix $x\in N(v)$. For each $z\in N(x)\setminus N[v]$, the edges
incident with $z$ that are opposite to $vx$ are precisely the edges
$zy$ with $y\in T(z)\setminus\{x\}$. Indeed, each such $y$ gives
the $4$-cycle $vxzyv$  because $v$ and $z$ are nonadjacent. Thus $z$ contributes exactly $|T(z)|-1$ opposite edges. Summing
the contributions beyond the first edge at each such $z$, we put
\[
  t_x=\sum_{\substack{z\in N(x)\setminus N[v]\\ |T(z)|\ge3}}
       (|T(z)|-2).
\]
Hence at most $|N(x)\setminus N[v]|+t_x$ edges with an endpoint
outside $N[v]$ are opposite to $vx$.

Now consider the edges of $Q=G[N(v)]$. An edge $ab$ of $Q$ is
opposite to $vx$ if and only if $ab\in E(Q-x)$ and at least one
of $a,b$ belongs to $N_Q(x)$. Let $q_x$ be the number of such edges
minus $d_Q(x)$, that is,
\[
  q_x=
  \bigl|\{ab\in E(Q-x):
          \{a,b\}\cap N_Q(x)\ne\varnothing\}\bigr|-d_Q(x).
\]
Note that $q_x$ may be negative. Put $s_x=t_x+q_x$.

\begin{lemma}\label{lem3}
For every $x\in N(v)$, we have $|A_x|\ge 2(D-d_G(x))+6-s_x$.
\end{lemma}

\begin{proof}
Fix $x\in N(v)$. Each color in $F_x$ occurs on an edge of $H$
that is either incident with $x$ or opposite to $vx$ on a $4$-cycle
of $G$. Since $H=G-v$, exactly $d_G(x)-1$ edges of $H$ are
incident with $x$.

By the preceding count, the number of edges opposite to $vx$ with
an endpoint outside $N[v]$ is at most
\[
  |N(x)\setminus N[v]|+t_x=d_G(x)-1-d_Q(x)+t_x.
\]
The remaining edges opposite to $vx$ lie in $Q$. By the definition
of $q_x$, there are exactly $d_Q(x)+q_x$ such edges. Thus
\begin{align*}
  |F_x|
  &\le (d_G(x)-1)+(d_G(x)-1-d_Q(x)+t_x)+(d_Q(x)+q_x)\\
  &= 2d_G(x)-2+s_x,
\end{align*}
where $s_x=t_x+q_x$. Since $A_x=\mathcal{C}\setminus F_x$ and
$|\mathcal{C}|=2D+4$, it follows that
\[
  |A_x|=2D+4-|F_x|\ge 2(D-d_G(x))+6-s_x. \qedhere
\]
\end{proof}

Let
\(
  Z=\{z\in V(G)\setminus N[v]: |T(z)|\ge3\},
  \mathcal T=\{T(z):z\in\mathcal Z\}.
\)

\begin{lemma}\label{lem4}
If $d_G(v)\ge3$, then
\[
  \sum_{T\in\mathcal T}(|T|-2)\le d_G(v)-2.
\]
Moreover, any two distinct members of $\mathcal T$ have at most two
vertices in common.
\end{lemma}

\begin{proof}
For distinct $z,z'\in Z$, every vertex in $T(z)\cap T(z')$
is adjacent to each of $v,z,z'$. Since $G$ is planar and hence
contains no $K_{3,3}$, we have $|T(z)\cap T(z')|\le2$.
As each $T(z)$ has at least three vertices in $Z$, distinct vertices of
$Z$ give distinct members of $\mathcal T$.

Suppose that $d_G(v)\ge3$. Let $B$ be the bipartite subgraph of $G$
with parts $N(v)$ and $\{v\}\cup Z$ containing all edges
between the two parts. Then
\[
  |V(B)|=d_G(v)+1+|Z|,
  \qquad
  |E(B)|=d_G(v)+\sum_{z\in Z}|T(z)|.
\]
The planar bipartite edge bound $|E(B)|\le2|V(B)|-4$ now gives
\[
  \sum_{T\in\mathcal T}(|T|-2)
  =\sum_{z\in Z}(|T(z)|-2)
  \le d_G(v)-2. \qedhere
\]
\end{proof}

We next express $q_x$ in terms of the edges of $Q$. Let $m=|E(Q)|$,
and for $x\in N(v)$ put $R_x=V(Q)\setminus N_Q[x]$. The edges of $Q$
opposite to $vx$ are precisely the edges of $Q-x$ with at least one
endpoint in $N_Q(x)$. There are $m-d_Q(x)-|E(Q[R_x])|$ such edges,
so
\[
  q_x=m-2d_Q(x)-|E(Q[R_x])|.
\]
Counting the same edges according to whether one or both endpoints
lie in $N_Q(x)$ gives
\begin{equation}\label{eq:delta-neighbor-form}
  q_x=|E(Q[N_Q(x)])|+|E_Q(N_Q(x),R_x)|-d_Q(x).
\end{equation}
A vertex of $Q$ is \emph{universal} if it is adjacent to every other
vertex of $Q$.

\begin{lemma}\label{lem5}
The graph $Q$ is outerplanar. For every $x\in N(v)$, let $d_G(v)=k$, the following
bounds hold.
\begin{enumerate}[label=\textup{(\roman*)}]
\item If $k=3$, then $q_x\le0$.
\item If $k=4$, then $q_x\le1$.
\item If $k=5$, then $q_x\le2$.
\end{enumerate}
In \textup{(ii)} and \textup{(iii)}, equality implies that $Q$ has
a universal vertex.
\end{lemma}

\begin{proof}
Consider the plane subgraph of $G$ induced by $N[v]$. Deleting $v$
leaves an embedding of $Q$ in which all vertices lie on the boundary
of a common face. Thus $Q$ is outerplanar.

Fix $x\in N(v)$ and suppose that $3\le k\le5$. We show that
$q_x\le k-3$ and examine when equality can hold. If $d_Q(x)=0$, i.e., $N_G(x)=0$, then by the definition of $q_x$, we have $q_x=0$, with equality in $q_x\le k-3$ only when $k=3$.
If $d_Q(x)=1$ and $a$ is the unique neighbor of $x$ in $Q$, then
\[
  q_x=d_Q(a)-2\le k-3,
\]
with equality only if $a$ is universal. If $d_Q(x)\ge3$, then
outerplanarity gives $m\le2k-3$, and hence
\[
  q_x\le m-2d_Q(x)\le2k-9<k-3.
\]

It remains to consider $d_Q(x)=2$. Write $N_Q(x)=\{a,b\}$, so that
$|R_x|=k-3$. At most one vertex of $R_x$ is adjacent to both $a$
and $b$. Indeed, two such vertices, together with $x$, would have
$v,a,b$ as common neighbors, giving a $K_{3,3}$ subgraph of $G$.
Consequently,
\[
  |E_Q(\{a,b\},R_x)|\le |R_x|+1.
\]
Since $Q[\{a,b\}]$ has at most one edge,
\eqref{eq:delta-neighbor-form} gives
\[
  q_x\le 1+(|R_x|+1)-2=|R_x|=k-3.
\]

If equality holds, then $ab\in E(Q)$, one vertex of $R_x$ is
adjacent to both $a$ and $b$, and every other vertex of $R_x$ is
adjacent to at least one of them. Since $|R_x|\le2$, one of $a,b$
is adjacent to every vertex of $R_x$ and is therefore universal
in $Q$.
\end{proof}

\begin{lemma}\label{lem6}
\begin{enumerate}[label=\textup{(\roman*)}]
\item If $d_G(v)=3$, then $s_x\le1$ for every $x\in N(v)$.
\item If $d_G(v)=4$, then $s_x\le3$ for every $x\in N(v)$,
      with equality for at most one such $x$.
\end{enumerate}
\end{lemma}

\begin{proof}
By the definition of $t_x$ and \cref{lem4}, we have
$t_x\le d_G(v)-2$ for every $x\in N(v)$. If $d_G(v)=3$, then
$q_x\le0$ by \cref{lem5}, so $s_x=t_x+q_x\le1$.

Now suppose that $d_G(v)=4$. Then $t_x\le2$ and, by \cref{lem5},
$q_x\le1$, so $s_x\le3$ for every $x\in N(v)$. Suppose that
distinct vertices $x,y\in N(v)$ satisfy $s_x=s_y=3$. Then
$t_x=t_y=2$ and $q_x=q_y=1$. By the equality condition in
\cref{lem5}, $Q$ has a universal vertex $u$. Since $Q-u$ has
three vertices,
\[
  q_u=|E(Q-u)|-3\le0.
\]
Thus $u\notin\{x,y\}$.

For every $z\in Z$, each vertex of $T(z)\setminus\{u\}$ is a
common neighbor of $v,u,z$. Since $G$ contains no $K_{3,3}$, we
have $|T(z)\setminus\{u\}|\le2$. As $|T(z)|\ge3$, every member
of $\mathcal T$ is a triple containing $u$. By \cref{lem4}, there
are at most two such triples. Since $t_x=t_y=2$, there are exactly
two, and both contain $x$ and $y$. Their intersection therefore
contains the three distinct vertices $u,x,y$, contrary to
\cref{lem4}.
\end{proof}

\begin{lemma}\label{lem7}
Let $D\ge5$ be an integer, let $G$ be a plane graph with
$\Delta(G)\le D$, and let $v\in V(G)$ satisfy $d_G(v)\le4$.
Then every $B$-coloring of $G-v$ using colors from $\mathcal C=[2D+4]$
extends to a $B$-coloring of $G$ using colors from $\mathcal C$.
\end{lemma}

\begin{proof}
Let $\varphi$ be such a coloring of $G-v$. It suffices to choose
pairwise distinct colors $c_x\in A_x$ for all $x\in N(v)$ and assign
$c_x$ to $vx$.

Suppose first that $d_G(v)\le2$.  For each $x\in N(v)$, every
edge of $G-v$ that is $B$-conflicting with $vx$ has an endpoint in
$N(v)$. Each vertex of $N(v)$ is incident with at most $D-1$ edges
of $G-v$, so $|F_x|\le2(D-1)$. Thus $|A_x|\ge6$, and we can choose
distinct colors for the at most two edges incident with $v$.

If $d_G(v)=3$, then $s_x\le1$ for every $x\in N(v)$ by \cref{lem6}.
By \cref{lem3}, each $A_x$ has at least five colors, so we can choose
distinct colors for the three edges incident with $v$.

Finally, suppose that $d_G(v)=4$. By \cref{lem3,lem6}, each $A_x$
has at least three colors, and at most one has fewer than four.
Choose a color first for an edge $vx$ for which $|A_x|$ is smallest.
Each of the remaining three edges has at least three available colors,
so we can color them in turn, avoiding all colors already chosen
at $v$. This extends $\varphi$ to $G$.
\end{proof}

\section{Structure at vertices of degree five}\label{sec:five-structure}
Throughout this section, let $G$ be a plane graph and fix
$v\in V(G)$ with $d_G(v)=5$. We retain the notation of
Section~\ref{sec:extension}. If every member of $\mathcal T$
has size three, then for each $x\in N(v)$, $t_x$ is the number
of members of $\mathcal T$ containing $x$.


We next estimate $s_x=t_x+q_x$ for $x\in N(v)$. Recall that
$Q=G[N(v)]$ and that exactly $d_Q(x)+q_x$ edges of $Q$ are
opposite to $vx$. The sum $\sum_{y\in N_Q(x)}(d_Q(y)-1)$ counts
each such edge once for each endpoint in $N_Q(x)$. Thus the edges
counted twice are precisely those of $Q[N_Q(x)]$. Since
$|N_Q(x)|=d_Q(x)$, we obtain
\begin{equation}\label{eq:delta-degree}
  q_x=\sum_{y\in N_Q(x)}(d_Q(y)-2)-|E(Q[N_Q(x)])|.
\end{equation}
\begin{lemma}\label{lem:triple-incidences}
If every member of $\mathcal T$ has size three, then at most three
vertices $x\in N(v)$ satisfy $t_x\ge2$. Moreover, if $|\mathcal T|=3$,
then at most one vertex belongs to all three members.
\end{lemma}

\begin{proof}
Since $d_G(v)=5$, \cref{lem4} gives
\[
  \sum_{T\in\mathcal T}(|T|-2)\le3.
\]
Each member of $\mathcal T$ has size at least three, so
$|\mathcal T|\le3$. If $|\mathcal T|=3$, then all three members
are triples.

For the first assertion, suppose that every member of $\mathcal T$
is a triple. If $|\mathcal T|\le1$, then $t_x\le1$ for every
$x\in N(v)$. If $|\mathcal T|=2$, then the vertices with $t_x\ge2$
are precisely those in the intersection of the two triples. By
\cref{lem4}, this intersection has size at most two.

Now suppose that $\mathcal T=\{T_1,T_2,T_3\}$, where $T_i=T(z_i)$
for $i\in\{1,2,3\}$. Every vertex of $N(v)$ belongs to at least
one of these triples. Indeed, if $x\in N(v)$ belonged to none of
them, then all three triples would remain in $G-x$. Since
$d_{G-x}(v)=4$, their total contribution of three would exceed
the bound of two given by \cref{lem4}.

Counting incidences with the three triples gives
$\sum_{x\in N(v)}t_x=9$. If at least four vertices satisfy $t_x\ge2$,
then four have $t_x=2$ and the fifth has $t_x=1$. Let $s$ be the
fifth vertex and relabel the triples so that $s\in T_3$. Since
$T_1$ and $T_2$ are distinct triples on the other four vertices,
we may write
\[
  T_1=\{p,q,r\},\qquad T_2=\{p,q,t\}.
\]
The multiplicities then force $T_3=\{r,t,s\}$. Each of $v,z_1,z_2$
is adjacent to both $p$ and $q$. These six edges, together with
the paths $vsz_3$, $z_1rz_3$, and $z_2tz_3$, form a subdivision
of $K_{3,3}$ with branch vertices $v,z_1,z_2$ on one side and
$p,q,z_3$ on the other. This contradicts planarity and proves the
first assertion.

For the second assertion, suppose that distinct vertices $a,b$
belong to all three triples. Write $T_i=\{a,b,c_i\}$ for
$i\in\{1,2,3\}$. Since the triples are distinct, so are
$c_1,c_2,c_3$. Each of $a,b$ is adjacent to each of $z_1,z_2,z_3$.
These six edges, together with the paths $vc_i z_i$ for
$i\in\{1,2,3\}$, form a subdivision of $K_{3,3}$ with branch
vertices $v,a,b$ on one side and $z_1,z_2,z_3$ on the other,
again contradicting planarity.
\end{proof}

\begin{lemma}\label{lem:five-local-bounds}
For every $x\in N(v)$, we have $s_x\le4$, with equality for at
most two vertices of $N(v)$.
\end{lemma}

\begin{proof}
For every $x\in N(v)$, \cref{lem4} gives $t_x\le3$.
For every $x\in N(v)$ and $z\in Z$, we have
$|N_Q(x)\cap T(z)|\le2$, since three vertices in this intersection
would form a $K_{3,3}$ with $v,x,z$.

Suppose first that $Q$ has no universal vertex. By \cref{lem5},
$q_x\le1$ for every $x\in N(v)$, so $s_x=t_x+q_x\le4$.
If $N(v)\in\mathcal T$, choose $z\in Z$ with $T(z)=N(v)$.
Since $|N_Q(x)\cap T(z)|\le2$ for every $x\in N(v)$.
Thus $\Delta(Q)\le2$, and \eqref{eq:delta-degree} gives $q_x\le0$
for every $x\in N(v)$. In this case, $s_x\le3$ throughout $N(v)$.

Now suppose that $N(v)\notin\mathcal T$ and that equality holds
for some $x$, so $t_x=3$. Since each member of $\mathcal T$ has
size three or four, at least two members contain $x$. Moreover,
the members containing $x$ already contribute three to
$\sum_{T\in\mathcal T}(|T|-2)$, so \cref{lem4} implies that every
member contains $x$. Thus all vertices attaining equality lie in
the intersection of any two distinct members of $\mathcal T$.
By \cref{lem4}, this intersection has size at most two.

Suppose next that $Q$ has a universal vertex $u$. For every $z\in Z$,
we have $|T(z)\setminus\{u\}|=|N_Q(u)\cap T(z)|\le2$.
Since $|T(z)|\ge3$, every member of $\mathcal T$ is a triple
containing $u$. In particular, $|\mathcal T|=t_u\le3$.
Since $Q$ is outerplanar and has five vertices, $|E(Q)|\le7$.
As $d_Q(u)=4$, we obtain
\[
  q_u=|E(Q-u)|-d_Q(u)=|E(Q)|-8\le-1.
\]
Hence $s_u\le2$.

For every $x\in N(v)\setminus\{u\}$, we have $t_x\le2$.
Indeed, if $t_x=3$, then $\mathcal T$ consists of three triples,
all containing both $u$ and $x$, contrary to
\cref{lem:triple-incidences}. By \cref{lem5}, $q_x\le2$, so
$s_x\le4$, with equality only if $t_x=2$. If three vertices
attained equality, then each of them, as well as $u$, would belong
to at least two triples. This contradicts
\cref{lem:triple-incidences}, which allows at most three such
vertices.
\end{proof}

Suppose that $\Delta(G)\le D$ and that $\varphi$ is a $B$-coloring
of $G-v$ using colors from $\mathcal C=[2D+4]$. For every
$x\in N(v)$, \cref{lem3} gives $|A_x|\ge6-s_x$. By
\cref{lem:five-local-bounds}, each $A_x$ has at least two colors,
and at most two of these sets have size two. Thus any three of
the sets include one with at least three colors. It follows that
Hall's condition holds for every subfamily of at most three sets.
It remains to verify the condition for subfamilies of four sets
and for the full family of five sets.

\begin{lemma}\label{lem:common-five-neighbors}
Let $G$ be a $3$-connected plane graph with $\delta(G)\ge5$, and
let $v$ be a $5$-vertex of $G$. If $z\in V(G)\setminus N[v]$
and $N(v)\subseteq N(z)$, then $d_G(z)\ge8$.
\end{lemma}

\begin{proof}
Let $K$ be the plane subgraph of $G$ formed by the edges joining
$\{v,z\}$ to $N(v)$. Since $d_G(v)=5$ and $N(v)\subseteq N(z)$,
$K$ is a copy of $K_{2,5}$ with five faces, each bounded by a
$4$-cycle of the form $vxzyv$ for distinct $x,y\in N(v)$.

We first show that at least three faces of $K$ contain vertices
of $G$ in their interiors. Fix $x\in N(v)$. If $x$ had three
neighbors in $N(v)$, then these three vertices would be common
neighbors of $v,z,x$, giving a $K_{3,3}$ subgraph of $G$. Thus $x$
has at most two neighbors in $N(v)$ and hence at most four in
$V(K)=N(v)\cup\{v,z\}$. Since $d_G(x)\ge5$, the vertex $x$ has a neighbor outside $V(K)$.
The edge joining $x$ to this neighbor lies, apart from $x$, in a
single face of $K$. Thus $x$ lies on the boundary of a face of $K$
containing this neighbor in its interior. Since $x$ was arbitrary,
the boundaries of such faces cover all five vertices of $N(v)$.
Each face of $K$ has exactly two vertices of $N(v)$ on its boundary,
so there are at least three such faces.

We next show that $z$ has a neighbor in each such face. Let $f$
be one of them, with boundary $vxzyv$. Every path in $G$ from a
vertex inside $f$ to a vertex outside its closure must meet this
boundary. All five neighbors of $v$ belong to $K$, so $v$ has no
neighbor inside $f$. If $z$ also had no neighbor inside $f$, then
such a path could first meet the boundary only at $x$ or $y$.
Deleting $x$ and $y$ would therefore separate the vertices inside
$f$ from the other three vertices of $N(v)$, contrary to the
$3$-connectivity of $G$.

Since distinct faces of $K$ have disjoint interiors, $z$ has at
least three distinct neighbors outside $V(K)$. Together with its
five neighbors in $N(v)$, this gives $d_G(z)\ge8$.
\end{proof}

\begin{lemma}\label{lem:four-critical}
Let $G$ be a $3$-connected plane graph with $\delta(G)\ge5$ and
$\Delta(G)\le6$, and let $v$ be a $5$-vertex of $G$. Then at most
three vertices $x\in N(v)$ satisfy $s_x\ge3$.
\end{lemma}

\begin{figure}[htbp]
\centering
\begin{tikzpicture}[
  scale=.9,
  every node/.style={font=\small},
  vertex/.style={
    circle,draw,fill=white,
    inner sep=1.8pt,line width=.45pt
  },
  every label/.style={inner sep=1pt},
  label distance=3pt
]
\coordinate (a) at (-3,0);
\coordinate (b) at ( 3,0);
\coordinate (z) at (0,{3*sqrt(3)});

\coordinate (c) at (-.80,2.75);
\coordinate (d) at ( .80,2.75);
\coordinate (v) at (0,1.70);
\coordinate (s) at (0,.95);
\coordinate (w) at (0,.35);

\fill[black!10] (v)--(a)--(b)--cycle;

\draw[line width=.5pt]
  (z)--(a) (z)--(b) (z)--(c) (z)--(d)
  (a)--(c)--(d)--(b)
  (v)--(c) (v)--(d) (v)--(s)
  (s)--(a) (s)--(b)
  (w)--(a) (w)--(b) (w)--(s);

\draw[line width=.95pt] (v)--(a)--(b)--cycle;

\node[vertex,label=below left:$a$]  at (a) {};
\node[vertex,label=below right:$b$] at (b) {};
\node[vertex,label=above:$z$]       at (z) {};
\node[vertex,label=left:$c$]        at (c) {};
\node[vertex,label=right:$d$]       at (d) {};
\node[vertex,label=15:$v$]          at (v) {};
\node[vertex,label=35:$s$]          at (s) {};
\node[vertex,label=35:$w$]          at (w) {};
\end{tikzpicture}
\caption{The triangulation $J$ in the proof of \cref{lem:four-critical}.
The cycle $vabv$ bounds the shaded region containing $s$ and $w$.
Its boundary vertices satisfy $d_J(v)=5$ and $d_J(a)=d_J(b)=6$.}
\label{fig:critical}
\end{figure}
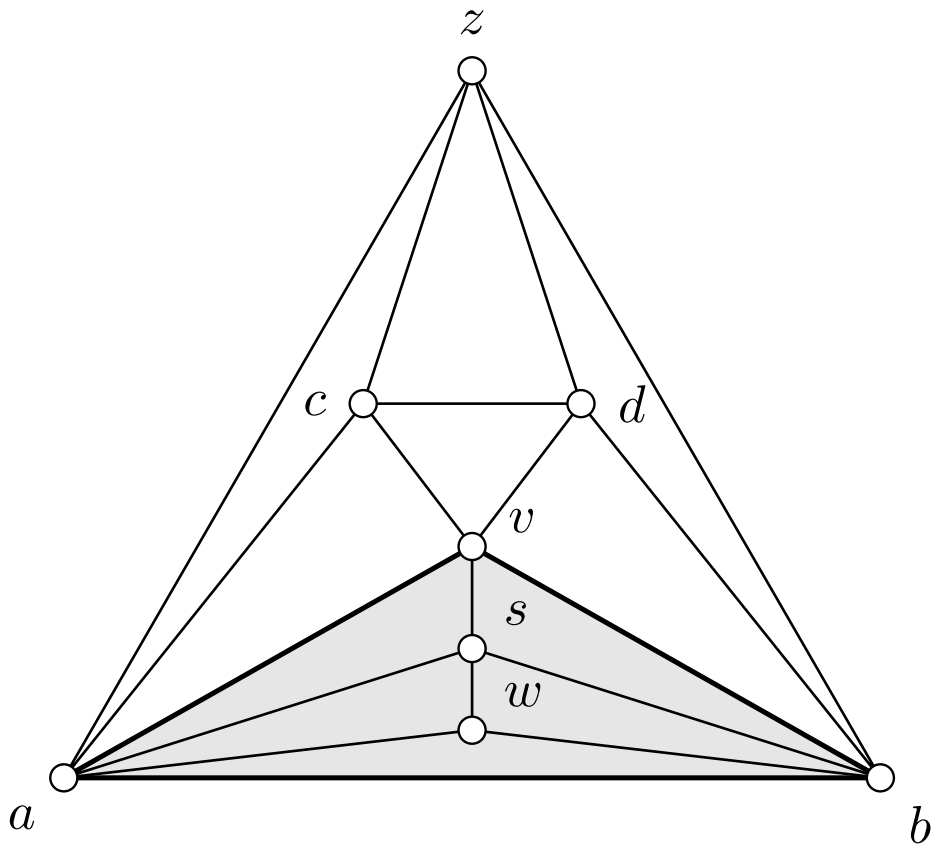

\begin{proof}
Suppose that at least four vertices $x\in N(v)$ satisfy $s_x\ge3$.
By \cref{lem:common-five-neighbors}, no member of $\mathcal T$
equals $N(v)$.

Suppose first that $Q$ has a universal vertex $u$. For each $z\in Z$,
at most two vertices of $T(z)$ can be distinct from $u$, since three
such vertices would form a $K_{3,3}$ with $v,u,z$. Thus every member
of $\mathcal T$ is a triple containing $u$. The four neighbors of
$u$ in $Q$, together with $v$ and the vertices of $Z$, give
$d_G(u)\ge5+|Z|$. Since $\Delta(G)\le6$, there is at most one such
triple. By \cref{lem5}, $q_x\le2$ for every $x\in N(v)$, so any
vertex with $s_x\ge3$ must have $t_x\ge1$ and hence belong to this
triple if it exists. This accounts for at most three vertices.

We may therefore assume that $Q$ has no universal vertex. By
\cref{lem5}, $q_x\le1$ for every $x\in N(v)$, so $s_x\ge3$
implies $t_x\ge2$. If every member of $\mathcal T$ were a triple,
\cref{lem:triple-incidences} would give at most three vertices
with $t_x\ge2$. Hence some $T(z)$ has size four. Let $s$ be the
unique vertex of $N(v)\setminus T(z)$. By \cref{lem4}, there is
at most one further member of $\mathcal T$, and if present, it is
a triple.

Let $K$ be the plane subgraph formed by the eight edges joining
$\{v,z\}$ to $T(z)$. This is a copy of $K_{2,4}$. Let $a,b$ be
the two vertices of $T(z)$ on the boundary of the face of $K$
containing $s$, and label the other two vertices $c,d$ so that
the cyclic order around $v$ in $K$ is $a,c,d,b$. An edge between
two vertices of $T(z)$ must join consecutive vertices in this
order, and an edge from $s$ to $T(z)$ can only end at $a$ or $b$.
Thus
\[
  E(Q)\subseteq\{ab,ac,cd,bd,as,bs\}.
\]
If a further triple $T(w)$ exists, it meets $T(z)$ in at most two
vertices by \cref{lem4}, so it contains $s$. The edge $sw$ places
$w$ in the same face of $K$ as $s$. Hence its two neighbors in
$T(z)$ are $a$ and $b$, giving $T(w)=\{a,b,s\}$.

Since $t_s\le1$ and $q_s\le1$, we have $s_s\le2$. Thus each of
$a,b,c,d$ satisfies $s_x\ge3$. In particular, by the definition of $t_c$, we have $t_c=2$ and then gives
$q_c>0$. Now $N_Q(c)\subseteq\{a,d\}$ and $d_Q(d)\le2$.
By \eqref{eq:delta-degree}, the only possible positive contribution
to $q_c$ comes from $a$. Hence $ac\in E(Q)$ and $d_Q(a)\ge3$.
As $N_Q(a)\subseteq\{b,c,s\}$, we obtain $N_Q(a)=\{b,c,s\}$.

The vertex $d$ is therefore the only vertex of $Q-a$ outside
$N_Q(a)$. Every edge of $Q-a$ has at least an endpoint in $N_Q(a)$ and
hence is opposite to $va$ on a $4$-cycle. By the definition of
$q_a$,
\[
  q_a=|E(Q-a)|-d_Q(a)=|E(Q)|-6\le0.
\]
Since $s_a=t_a+q_a\ge3$ and $t_a\le3$ by \cref{lem4}, we must
have $q_a=0$ and $t_a=3$. The first equality forces all six
possible edges of $Q$ to be present. The second forces the
additional triple $T(w)=\{a,b,s\}$, since $T(z)$ contributes
only two to $t_a$.

Let $J$ be the union of $Q$ and all edges of $G$ joining
$\{v,z,w\}$ to $N(v)$, as shown in Figure~\ref{fig:critical}.
The plane graph $J$ has eight vertices and eighteen edges, so
it is a triangulation and $G[V(J)]=J$. Since $d_J(a)=d_J(b)=6$
and $\Delta(G)\le6$, neither $a$ nor $b$ has a neighbor outside
$J$.

Finally, $d_J(s)=4$ and $d_G(s)\ge5$, so $s$ has a neighbor
outside $J$ in a face $f$ of $J$ incident with $s$. Since
$N_J(s)=\{v,w,a,b\}$ and $vw\notin E(J)$, the triangular boundary
of $f$ contains a vertex $u\in\{a,b\}$. This vertex has no
neighbor in the interior of $f$. Deleting the other two boundary
vertices therefore separates the vertices inside $f$ from the
vertices of $J$ outside its boundary, contrary to the
$3$-connectivity of $G$.
\end{proof}

Under the hypotheses of \cref{lem:four-critical}, fix an integer
$D\ge\Delta(G)$ and a $B$-coloring of $G-v$ using colors from
$\mathcal{C}=[2D+4]$. Every four-element set $X\subseteq N(v)$
contains a vertex $x$ with $s_x\le2$. For this vertex,
\cref{lem3} gives
\[
  \left|\bigcup_{y\in X} A_y\right|
  \ge |A_x|
  \ge 2(D-d_G(x))+6-s_x
  \ge 4=|X|.
\]
Thus Hall's inequality holds for every four-element subset of $N(v)$.

\section{Common forbidden colors}\label{sec:common}

Let $v$ be a $5$-vertex of a plane graph $G$, with
$N(v)=\{v_0,\ldots,v_4\}$. Let $\varphi$ be a $B$-coloring of
$G-v$ using colors from $\mathcal{C}$. Let $t$ be the number of
colors forbidden on all five edges $vv_0,\ldots,vv_4$, so that
\[
  t=\left|\bigcap_{i=0}^{4} F_{v_i}\right|.
\]
Since $A_{v_i}=\mathcal{C}\setminus F_{v_i}$ for each $i$, we have
\[
  \left|\bigcup_{i=0}^{4} A_{v_i}\right|=|\mathcal{C}|-t.
\]
Thus Hall's inequality for the full family $(A_{v_i})_{i=0}^{4}$
is equivalent to $t\le|\mathcal{C}|-5$.

Recall that $Q=G[N(v)]$. An edge $v_iv_j\in E(Q)$ is a
\emph{dominating edge} of $Q$ if $N_Q[v_i]\cup N_Q[v_j]=V(Q)$.
Let $m_{\mathrm{de}}(Q)$ denote the number of such edges.
For each $k\in\{0,\ldots,4\}$, the edges $v_iv_j$ and $vv_k$
are $B$-conflicting in $G$ precisely when
$v_k\in N_Q[v_i]\cup N_Q[v_j]$. Hence $v_iv_j$ is a dominating
edge of $Q$ if and only if it is $B$-conflicting with all five
edges incident with $v$.

\begin{lemma}\label{lem:nondominant}
If $Q$ has no universal vertex and $m_{\mathrm{de}}(Q)>0$, then
$|E(Q)|-m_{\mathrm{de}}(Q)\ge2.$
\end{lemma}

\begin{proof}
Since $m_{\mathrm{de}}(Q)>0$, some edge $v_iv_j$ satisfies
$N_Q[v_i]\cup N_Q[v_j]=V(Q)$. Its endpoints together have at
least three neighbors among the remaining three vertices, so at
least one endpoint has degree at least three in $Q$. Since $Q$ has no
universal vertex, $\Delta(Q)=3$. Relabel the vertices so that
$N_Q(v_0)=\{v_1,v_2,v_3\}$. Every neighbor of $v_4$ is then
also a neighbor of $v_0$. As $Q$ contains no $K_{2,3}$, the
vertices $v_0$ and $v_4$ have at most two common neighbors.
Hence $d_Q(v_4)\le2$.

If $d_Q(v_4)\le1$, then at least two of $v_1,v_2,v_3$ are
nonadjacent to $v_4$. For each such vertex $v_i$, the edge
$v_0v_i$ fails to dominate $v_4$. This gives two distinct
edges that are not dominating.

If $d_Q(v_4)=2$, relabel $v_1,v_2,v_3$ so that
$N_Q(v_4)=\{v_1,v_2\}$. Then $v_0v_3$ fails to dominate $v_4$.
Moreover, $v_1$ and $v_2$ already have two common neighbors,
$v_0$ and $v_4$. Since $Q$ contains no $K_{2,3}$, at least one
of $v_1,v_2$, say $v_i$, is nonadjacent to $v_3$. Thus $v_iv_4$
fails to dominate $v_3$, giving a second edge that is not
dominating.

In either case, $Q$ has at least two distinct edges that are not
dominating. Hence
\begin{equation*}
  |E(Q)|-m_{\mathrm{de}}(Q)\ge2. \qedhere
\end{equation*}
\end{proof}

For $j\in\{3,4\}$, let $n_j$ denote the number of members of
$\mathcal{T}$ of size $j$, and put
\[
  K=\sum_{i=0}^{4}\bigl(d_G(v_i)-1\bigr).
\]

\begin{lemma}\label{lem:common-count}
If $N(v)\notin\mathcal{T}$, then
\begin{align}
  2t &\le K-|E(Q)|+m_{\mathrm{de}}(Q), \label{eq:count-two}\\
  3t &\le K+m_{\mathrm{de}}(Q)+3n_3+4n_4. \label{eq:count-three}
\end{align}
\end{lemma}

\begin{proof}
Let $E'$ be the set of edges of $G-v$ with at least one endpoint
in $N(v)$. These are precisely the edges of $G-v$ that are
$B$-conflicting in $G$ with at least one of $vv_0,\ldots,vv_4$.
The sum $K$ counts each edge of $Q$ twice and every other edge
of $E'$ once. Hence $|E'|=K-|E(Q)|$.

For each $e\in E'$, let $r(e)$ be the number of edges among
$vv_0,\ldots,vv_4$ that are $B$-conflicting with $e$ in $G$.
If $e\in E(Q)$, then $r(e)=5$ exactly when $e$ is a dominating
edge of $Q$. If $e=zv_i$ with $z\notin N[v]$, then $e$ is
$B$-conflicting with $vv_j$ exactly when $v_j\in T(z)$.
Thus $r(zv_i)=|T(z)|$.

By \cref{lem4}, distinct vertices of $Z$ give distinct members
of $\mathcal{T}$. Hence, for $j\in\{3,4\}$, exactly $n_j$ vertices
$z\in Z$ satisfy $|T(z)|=j$, and each contributes exactly $j$
edges $e$ with $r(e)=j$. Since $N(v)\notin\mathcal{T}$, every
edge $e\in E'\setminus E(Q)$ satisfies $r(e)\le4$, and exactly
$3n_3+4n_4$ of these edges satisfy $r(e)\ge3$. It follows that
\[
  \bigl|\{e\in E':r(e)=5\}\bigr|=m_{\mathrm{de}}(Q),
  \qquad
  \bigl|\{e\in E':r(e)\ge3\}\bigr|
  \le |E(Q)|+3n_3+4n_4.
\]

For each common forbidden color $\gamma$, every edge among
$vv_0,\ldots,vv_4$ is $B$-conflicting with at least one edge
of color $\gamma$ in $E'$. Hence the sum of $r(e)$ over all
such edges $e$ of color $\gamma$ is at least five.
If $\gamma$ occurs on only one edge $e\in E'$, then $r(e)=5$.
Hence at most $m_{\mathrm{de}}(Q)$ common forbidden colors occur
only once in $E'$. Every other common forbidden color occurs at
least twice, giving
\[
  2t\le |E'|+m_{\mathrm{de}}(Q)
     =K-|E(Q)|+m_{\mathrm{de}}(Q).
\]

For the second bound, give each edge $e\in E'$ weight
$\lceil r(e)/2\rceil$. For each common forbidden color $\gamma$,
the edges of color $\gamma$ in $E'$ have total weight at least
$\lceil 5/2\rceil=3$. Since each edge has only one color, the
total weight of $E'$ is at least $3t$. Each edge $e\in E'$
contributes one unit of weight, a second if $r(e)\ge3$, and a
third if $r(e)=5$. Therefore
\begin{equation*}
  3t \le |E'|+\bigl(|E(Q)|+3n_3+4n_4\bigr)+m_{\mathrm{de}}(Q)
     = K+m_{\mathrm{de}}(Q)+3n_3+4n_4. \qedhere
\end{equation*}
\end{proof}

For the palette $\mathcal{C}=[2D+4]$, the required inequality is
$t\le2D-1$. In Section~\ref{sec:main-proof}, we use
\cref{lem:common-count} to verify it for $D\in\{5,6,7\}$.

\section{Proof of the main theorem}\label{sec:main-proof}

We first show how to combine $B$-colorings across a vertex cut
of size at most two.

\begin{lemma}\label{lem:small-separator-gluing}
Let $X$ be a vertex cut of size at most two in a connected graph $G$,
and let $C_1,\ldots,C_r$ be the vertex sets of the components of $G-X$.
If $k\ge2\Delta(G)$ is an integer and each $G[X\cup C_i]$ admits
a $B$-coloring from $[k]$, then so does $G$.
\end{lemma}

\begin{proof}
For each $i\in[r]$, let $H_i=G[X\cup C_i]$ and choose a $B$-coloring
$\varphi_i$ of $H_i$ from $[k]$. 
Let $\Gamma_i$ be the set of colors used by
$\varphi_i$ on the edges in $E_G(X,C_i)$.

If $X$ is independent, then
\[
  \sum_{i=1}^{r}|\Gamma_i|
  \le \sum_{x\in X}d_G(x)
  \le 2\Delta(G)\le k.
\]
We can therefore choose pairwise disjoint subsets
$\Gamma'_1,\ldots,\Gamma'_r$ of $[k]$ with
$|\Gamma'_i|=|\Gamma_i|$ for each $i\in[r]$.

Otherwise, assume that $X=\{u,v\}$ with $uv\in E(G)$, first permute the colors in each $\varphi_i$ so that $\varphi_i(uv)=1$. Every edge in
$E_G(X,C_i)$ is adjacent to $uv$. Since $\varphi_i$ is proper
and $\varphi_i(uv)=1$, we have $1\notin\Gamma_i$. Moreover,
\[
  \sum_{i=1}^{r}|\Gamma_i|
  \le d_G(u)+d_G(v)-2
  \le 2\Delta(G)-2\le k-1.
\]
In this case, we can choose pairwise disjoint subsets
$\Gamma'_1,\ldots,\Gamma'_r$ of $[k]\setminus\{1\}$ with
$|\Gamma'_i|=|\Gamma_i|$ for each $i\in[r]$.

For each $i\in[r]$, extend a bijection from $\Gamma_i$ to
$\Gamma'_i$ to a permutation of $[k]$. When $X=\{u,v\}$ and
$uv\in E(G)$, choose this permutation to fix color $1$, which
is possible since $1\notin\Gamma_i\cup\Gamma'_i$. Apply the
permutation to $\varphi_i$. The resulting colorings agree on
$E(G[X])$ and hence define an edge-coloring of $G$. It is proper
on each $H_i$. At each vertex of $X$, edges joining it to
different components of $G-X$ receive colors from disjoint sets,
so the coloring is proper on $G$.

Every $4$-cycle contained in some $H_i$ is rainbow. Now let $C$
be a $4$-cycle containing vertices $x\in C_i$ and $y\in C_j$
for distinct $i,j$. Both $x$-$y$ paths on $C$ meet $X$. Since
these paths are internally disjoint, the other two vertices of
$C$ must be distinct vertices of $X$. Thus $X=\{u,v\}$ and,
up to reversal, $C=uxvyu$. The edges $ux$ and $xv$ have distinct
colors in $\Gamma'_i$, and the edges $vy$ and $yu$ have distinct
colors in $\Gamma'_j$. Since $\Gamma'_i\cap\Gamma'_j=\varnothing$,
$C$ is rainbow. Hence the combined coloring is a $B$-coloring of $G$.
\end{proof}

\begin{proof}[Proof of Theorem~\ref{thm:planar-bound}]
Fix an integer $D\ge5$, and let $\mathcal{C}=[2D+4]$. Suppose that
some planar graph of maximum degree at most $D$ has no $B$-coloring
from $\mathcal{C}$. Choose such a graph $G$ with the fewest vertices
and fix a plane embedding of $G$.

The graph $G$ is connected, since its components can be colored
separately. If $G$ had a vertex $x$ of degree at most four, then
$G-x$ would have a $B$-coloring from $\mathcal{C}$ by minimality,
and \cref{lem7} would extend it to $G$. Hence $\delta(G)\ge5$.
If $G$ had a vertex cut $X$ of size at most two, then for each
component $C$ of $G-X$, the graph $G[X\cup V(C)]$ would have
fewer vertices than $G$ and hence admit a $B$-coloring from
$\mathcal{C}$. Since $|\mathcal{C}|=2D+4\ge2\Delta(G)$,
\cref{lem:small-separator-gluing} would give a $B$-coloring of $G$
from $\mathcal{C}$. Thus $G$ is $3$-connected.

Extend $G$ to a plane triangulation $G'$ on the same vertex set.
By Franklin's theorem~\cite[p.~227]{Franklin1922}, $G'$ has a
$5$-vertex $v$ with at least two neighbors of degree at most six.
Since  $5\le d_G(v)\le d_{G'}(v)=5$, we have
$N_G(v)=N_{G'}(v)$. Thus we may write $N_G(v)=\{v_0,\ldots,v_4\}$
so that $d_G(v_0),d_G(v_1)\le6$.

By minimality, $G-v$ has a $B$-coloring $\varphi$ from
$\mathcal{C}$. For each $x\in N(v)$, let
$A_x=\mathcal{C}\setminus F_x$ be the set of available colors
for $vx$. By \cref{lem1}, it suffices to verify Hall's condition
for the family $(A_{v_i})_{i=0}^{4}$.

By \cref{lem3,lem:five-local-bounds}, for every $x\in N(v)$,
\[
  |A_x|\ge 2(D-d_G(x))+6-s_x\ge2.
\]
Moreover, $|A_x|=2$ requires $s_x=4$, which occurs for at most
two neighbors of $v$. Thus every subfamily of three sets contains
a set of size at least three, and Hall's inequality holds for
every subfamily of at most three sets.

Consider a subfamily of four sets. If $D\ge7$, then for
$i\in\{0,1\}$ we have
\[
  |A_{v_i}|\ge2(D-6)+6-4=2D-10\ge4.
\]
Every subfamily of four sets contains at least one of $A_{v_0}$
and $A_{v_1}$. If $D\in\{5,6\}$, then \cref{lem:four-critical}
shows that among any four neighbors of $v$ there is a vertex $x$
with $s_x\le2$. For this vertex, \cref{lem3} gives $|A_x|\ge4$.
Thus Hall's inequality holds for every subfamily of four sets.

It remains to show that the union of all five sets has size at
least five. If $D\ge8$, then $|A_{v_0}|\ge2D-10\ge6$, so assume
that $D\in\{5,6,7\}$. By \cref{lem:common-five-neighbors}, any
vertex outside $N[v]$ adjacent to all five neighbors of $v$ would
have degree at least eight. Since $\Delta(G)\le7$, it follows
that $N(v)\notin\mathcal{T}$.

Recall that $Q=G[N(v)]$. Suppose first that $Q$ has a universal
vertex $u$. Each $z\in N(u)\setminus N[v]$ is adjacent to at most
two vertices of $N(v)\setminus\{u\}$, since three such vertices
would form a $K_{3,3}$ with $v,u,z$. Hence $|T(z)|\le3$, so
each such $z$ contributes at most one to $t_u$. Since $u$ is
adjacent to $v$ and to the other four vertices of $Q$, we have
\[
  t_u\le d_G(u)-5\le D-5.
\]
Every edge of $Q-u$ is opposite to $vu$ on a $4$-cycle. Since
$d_Q(u)=4$ and the outerplanar graph $Q$ has at most seven edges,
\[
  q_u=|E(Q-u)|-d_Q(u)=|E(Q)|-8\le-1.
\]
It follows that $s_u=t_u+q_u\le D-6$. By \cref{lem3},
\[
  |A_u|\ge6-s_u\ge12-D\ge5.
\]
Thus the union of all five sets has size at least five in this case.

Now suppose that $Q$ has no universal vertex. As in
Section~\ref{sec:common}, write
\[
  t=\left|\bigcap_{i=0}^{4}F_{v_i}\right|,
  \qquad
  K=\sum_{i=0}^{4}\bigl(d_G(v_i)-1\bigr),
\]
and let $n_j$ be the number of members of $\mathcal{T}$ of size
$j$ for $j\in\{3,4\}$. If $m_{\mathrm{de}}(Q)>0$, then
\cref{lem:nondominant} and \eqref{eq:count-two} give
\[
  2t\le K-|E(Q)|+m_{\mathrm{de}}(Q)\le K-2.
\]
If $m_{\mathrm{de}}(Q)=0$, then \cref{lem4} gives
$n_3+2n_4\le3$, and \eqref{eq:count-three} yields
\[
  3t\le K+3n_3+4n_4\le K+9.
\]

For $D\in\{5,6\}$, we have $K\le5(D-1)$. For $D=7$, the two
neighbors $v_0,v_1$ of degree at most six give
$K\le2\cdot5+3\cdot6=28$. Since $t$ is an integer, the preceding
inequalities give the following bounds.
\begin{center}
\begin{tabular}{@{}lccc@{}}
\toprule
$D$ & $5$ & $6$ & $7$ \\
\midrule
Upper bound on $K$ & $20$ & $25$ & $28$ \\
Upper bound on $t$ when $m_{\mathrm{de}}(Q)>0$
  & $9$ & $11$ & $13$ \\
Upper bound on $t$ when $m_{\mathrm{de}}(Q)=0$
  & $9$ & $11$ & $12$ \\
\bottomrule
\end{tabular}
\end{center}
In each case $t\le2D-1$. Therefore,
\[
  \left|\bigcup_{i=0}^{4}A_{v_i}\right|
  =|\mathcal{C}|-t
  \ge (2D+4)-(2D-1)=5.
\]

Hall's condition now holds for every subfamily of
$(A_{v_i})_{i=0}^{4}$. By Hall's theorem, this family has a system
of distinct representatives. By \cref{lem1}, $\varphi$ therefore
extends to a $B$-coloring of $G$ from $\mathcal{C}$, contrary to
the choice of $G$.
\end{proof}

\section*{Declaration of competing interests}

The authors declare that they have no competing interests.

\section*{Declaration of AI use}

The authors used AI to improve the language and readability of the complete manuscript. All mathematical results and proofs were developed and verified independently by the authors.

\end{document}